\documentclass[11pt]{amsart}

\usepackage[margin=2.7cm]{geometry}
\usepackage{amsmath,amssymb,amsthm}
\usepackage{cite}
\usepackage[dvipsnames]{xcolor}
\usepackage[colorlinks=true,linkcolor=blue!60!black,citecolor=blue!60!black,urlcolor=blue!60!black]{hyperref}
\usepackage{aliascnt}

\usepackage[capitalise,nameinlink]{cleveref}
\usepackage{tikz}

\newcommand{\E}{\mathbb{E}}
\newcommand{\R}{\mathbb{R}}
\newcommand{\eps}{\varepsilon}
\newcommand{\dd}{\,\mathrm{d}}
\newcommand{\cA}{\mathcal{A}}

\newcommand{\cG}{\mathcal{G}}

\newcommand{\cF}{\mathcal{F}}
\newcommand{\cP}{\mathcal{P}}
\newcommand{\simad}{\sim_{\mathrm{ad}}}
\newcommand{\Linf}{L^\infty}
\newcommand{\Ldual}{(L^\infty)^\ast}

\def\Xint#1{\mathchoice
  {\XXint\displaystyle\textstyle{#1}}%
  {\XXint\textstyle\scriptstyle{#1}}%
  {\XXint\scriptstyle\scriptscriptstyle{#1}}%
  {\XXint\scriptscriptstyle\scriptscriptstyle{#1}}%
  \!\int}
\def\XXint#1#2#3{{\setbox0=\hbox{$#1{#2#3}{\int}$}
  \vcenter{\hbox{$#2#3$}}\kern-.5\wd0}}
\def\fint{\Xint-}

\newtheorem{theorem}{Theorem}[section]
\newtheorem{maintheorem}{Theorem}

\newcommand{\newsharedtheorem}[2]{%
  \newaliascnt{#1}{theorem}%
  \newtheorem{#1}[#1]{#2}%
  \aliascntresetthe{#1}}

\newsharedtheorem{proposition}{Proposition}
\newsharedtheorem{lemma}{Lemma}
\newsharedtheorem{corollary}{Corollary}
\theoremstyle{definition}
\newsharedtheorem{definition}{Definition}
\newsharedtheorem{example}{Example}
\theoremstyle{remark}
\newsharedtheorem{remark}{Remark}

\crefname{theorem}{Theorem}{Theorems}
\crefname{maintheorem}{Theorem}{Theorems}
\crefname{proposition}{Proposition}{Propositions}
\crefname{lemma}{Lemma}{Lemmas}
\crefname{corollary}{Corollary}{Corollaries}
\crefname{definition}{Definition}{Definitions}
\crefname{example}{Example}{Examples}
\crefname{remark}{Remark}{Remarks}
\crefname{figure}{Figure}{Figures}

\numberwithin{equation}{section}

\begin{document}

\title{Adapted law invariant risk measures have the Fatou property}

\author{Walter Schachermayer}
\author{Maxime Sylvestre}

\thanks{W.~Schachermayer: Faculty of Mathematics, University of Vienna}
\thanks{M.~Sylvestre: Faculty of Mathematics, University of Vienna. \textit{Email}: \href{mailto:maxime.sylvestre@univie.ac.at}{\texttt{maxime.sylvestre@univie.ac.at}}\nopunct}

\begin{abstract}
Jouini, Schachermayer and Touzi proved that every law invariant convex risk measure has the Fatou property. We prove the analogue for the more general notion of adapted law invariant convex risk measures. The main result states that every convex, weak$^\ast$ closed, adapted law invariant subset $C$ of $(L^\infty)^\ast$ is the weak$^\ast$ closure of $C\cap L^1$; equivalently, every convex, norm closed, adapted law invariant subset of $L^\infty$ is $\sigma(L^\infty,L^1)$-closed.
\end{abstract}


\maketitle

\section{Introduction}

A static risk measure $R\colon\Linf(\Omega,\cF,P)\to\R$ is law invariant if $R(X)$ depends only on the law of $X$ (see, e.g. \cite{FS02}). A key regularity property in the duality theory of risk measures is the Fatou property:
\begin{equation*}
    R(X)\le\liminf_{n\to\infty}R(X_n)\qquad\text{whenever } X_n\to X \text{ a.s. and } \sup_n\|X_n\|_\infty<\infty .
\end{equation*}
For convex risk measures \cite{ADEH99,FS02} the Fatou property is equivalent to $\sigma(\Linf,L^1)$-lower semicontinuity which fuels Kusuoka's dual characterization of law invariant coherent risk measures \cite{Kus01} and its extension to convex risk measures \cite{FG05}. Jouini, Schachermayer and Touzi \cite{JST06} showed that on a standard probability space this assumption is redundant: law invariant convex risk measures automatically have the Fatou property. The core of their argument is \cite[Proposition~4.1]{JST06}: if $C\subset\Ldual$ is convex, weak$^\ast$ closed and law invariant, then $C\cap L^1$ is weak$^\ast$ dense in $C$. This result solved the regularity question for static law invariant convex risk measures.

In a dynamic setting, Beiglb\"ock, Pesenti and Sylvestre \cite{BPS26} recently proposed a weakening of the law invariance principle. Indeed, combined with time consistency, law invariance makes the class of dynamic risk measures collapse essentially to the entropic family \cite{KS09} which therefore is a rather narrow concept. In order to enlarge this class, the authors of \cite{BPS26} propose the concept of adapted law invariance: two random variables are said to have the same adapted law when they have the same law together with the same way of revealing information over time \cite{HK84,Pfl09,BBP24,BPfS24,BPS25}.  \cite{BPS26} showed that, for time consistent dynamic risk measures on the standard filtered probability space, that is, the cube $[0,1]^N$ with Lebesgue measure and its coordinate filtration, adapted law invariance is equivalent to a recursive representation by one-step conditional lifts of static law invariant risk measures, and they deduced a nested adapted Kusuoka representation. As in Kusuoka's theorem, their characterization assumes that the initial risk functional $R_0$ has the Fatou property. However the question of whether this assumption held automatically was left open.

In this paper we show that, as in the static case, this assumption is automatically satisfied.

\begin{maintheorem}\label{thm:A}
    On the standard filtered cube, every convex, weak$^\ast$ closed, adapted law invariant subset $C$ of $\Ldual$ is the weak$^\ast$ closure of $C\cap L^1$. Equivalently, every convex, norm closed, adapted law invariant subset of $\Linf$ is $\sigma(\Linf,L^1)$-closed.
\end{maintheorem}

\begin{maintheorem}\label{thm:B}
    Every convex adapted law invariant risk measure on the standard filtered cube has the Fatou property.
\end{maintheorem}
\cref{thm:A} will be proved as \cref{thm:dense,cor:closed} and \cref{thm:B} will be proved as \cref{prop:dynamic}.

\subsection*{Organization of the paper}
In \cref{sec:setting} we introduce the necessary adapted law invariant counterparts to law invariant concepts. \Cref{sec:results} shows the main results and their natural consequences. It derives them from the two ingredients, which are proved in \cref{sec:stability,sec:approx}.

\section{Setting and notations}\label{sec:setting}

\subsection{Standard filtered probability space}
Throughout, we will work on a standard filtered probability space which we take w.l.o.g. to be the standard filtered cube. Fix a time horizon $N\ge1$:
\begin{equation*}
    U_N=\big([0,1]^N,\mathcal B([0,1]^N),\lambda^{\otimes N},(\cF_t)_{t=0}^N\big),\qquad \cF_t=\sigma(\pi_1,\dots,\pi_t),
\end{equation*}
where $\lambda$ is Lebesgue measure over $[0,1]$ and $\lambda^{\otimes N}$ is the product measure over $[0,1]^N$, $\pi_t$ is the projection onto the $t$-th coordinate and $\cF_0$ is trivial. When no confusion arises, we also write $\lambda$ for $\lambda^{\otimes t}$. We write $x_{1:t}=(x_1,\dots,x_t)$, and we let $p_{1:t}\colon[0,1]^N\to[0,1]^{t}$ denote the projection onto the first $t$ coordinates. For $E\subset[0,1]^t$ and $x\in[0,1]^{t-1}$, the fibre of $E$ above $x$ is
\begin{equation*}
    E^x=\{y\in[0,1]:(x,y)\in E\}.
\end{equation*}

\subsection{Finitely additive measures}
The main result of the paper pertains to the topological properties of convex, adapted law invariant sets in $\Ldual$; we now clarify this notation. Let $\Linf=\Linf(U_N)$ with norm $\|\cdot\|_\infty$, and let $\Ldual$ be its dual, with norm $\|\cdot\|$. We identify $Y\in L^1$ with the functional $X\mapsto\E[XY]$, so that $L^1(U_N)\subset\Ldual$. The set $\Linf(U_N;\R^q)$ is the space of bounded random vectors valued in $\R^q$ equipped with the supremum norm. All the definitions for $\Linf$ and its dual are extended componentwise to $\Linf(U_N;\R^q)$ and its dual $\Linf(U_N;\R^q)^\ast$.

The elements of $\Ldual$, respectively $\Linf(U_N;\R^q)^\ast$, are bounded finitely additive measures, respectively bounded finitely additive vector valued measures, which are absolutely continuous with respect to  $\lambda^{\otimes N}$. For $\mu\in\Ldual$ and a measurable set $E$ we write $\mu(E)=\langle\mu,1_E\rangle$.

For $\mu \in \Linf(U_N;\R^q)^\ast$ the measure $\vert \mu \vert \in \Linf(U_N;\R)^\ast_+$ is its total variation measure.

Let $\cG$ be a finite sub-$\sigma$-algebra of Borel sets, identified with the finite partition formed by its atoms. For $X\in\Linf$,
\begin{equation*}
    \E[X\mid\cG]=\sum_{G\in\cG,\ \lambda(G)>0}1_G\fint_GX\dd\lambda, \qquad \text{where} \quad \fint_GX\dd\lambda=\frac{1}{\lambda(G)}\int_GX\dd\lambda.
\end{equation*}
Following \cite[(22)--(23)]{JST06}, the conditional expectation of $\mu\in\Ldual$ is defined by duality as:
\begin{equation}\label{eq:cond-exp-dual}
    \langle\E[\mu\mid\cG],X\rangle=\langle\mu,\E[X\mid\cG]\rangle,\qquad X\in\Linf .
\end{equation}
We will use the key observation that if $\cG$ is finite then $\E[\mu\mid\cG]\in L^1$.

\subsection{Adapted laws and adapted law invariance}
For $k\ge0$, write $\cP^0_b(\R)=\R$ and $\cP^{k+1}_b(\R)=\cP_b(\cP^k_b(\R))$, where $\cP_b$ denotes Borel probability measures with bounded support, with the usual Borel structures.
Following \cite{BPS25,BPS26}, the adapted law of $X\in\Linf(U_N)$ is the iterated conditional law
\begin{equation*}
    \mathcal L^{\mathrm{ad}}(X)=\mathcal L\big(\mathcal L(\cdots\mathcal L(X\mid\cF_{N-1})\cdots\mid\cF_1)\big)\in\cP^N_b(\R).
\end{equation*}
Recursively, $\mathcal L^{\mathrm{ad}}(X)=\mathcal L_0(X)$, where $\mathcal L_N(X)=X$ and $\mathcal L_t(X)=\mathcal L(\mathcal L_{t+1}(X)\mid\cF_t)$ is the regular conditional law of the $\cP^{N-t-1}_b(\R)$-valued random variable $\mathcal L_{t+1}(X)$ given $\cF_t$; since $\cF_0$ is trivial, $\mathcal L^{\mathrm{ad}}(X)$ is deterministic.
Two random variables with the same adapted law have the same law, and they also reveal information about themselves in the same way over time.
Through the information process \cite[Section~9]{BPS25}, equality of adapted laws is the equivalence of processes of Hoover and Keisler \cite{HK84}, which can also be described by Pflug's nested distributions \cite{Pfl09}, by the adapted Wasserstein distance \cite{BBP24}, or by Markovian lifts \cite{BPfS24}; see also \cite{BBBE20}.
Every element of $\cP^N_b(\R)$ is the adapted law of some $X\in\Linf(U_N)$ \cite[Proposition~6.2]{BPS25}, \cite[Remark~2.11]{BPS26}, so $U_N$ plays for adapted laws the role that $[0,1]$ plays for laws.

\begin{definition}\label{def:ali}
    Two random variables $X,\tilde X\in\Linf(U_N)$ have the same adapted law, written $X\simad\tilde X$, if $\mathcal L^{\mathrm{ad}}(X)=\mathcal L^{\mathrm{ad}}(\tilde X)$.
    \begin{enumerate}
        \item A function $f\colon\Linf(U_N)\to[-\infty,\infty]$ is \emph{adapted law invariant} if $f(X)=f(\tilde X)$ whenever $X\simad\tilde X$.
        \item A set $D\subset\Linf(U_N)$ is \emph{adapted law invariant} if $X\in D$ and $\tilde X\simad X$ imply $\tilde X\in D$.
        \item A nonempty weak$^\ast$ closed convex set $C\subset\Ldual$ is \emph{adapted law invariant} if its support function
        \begin{equation*}
            \Phi_C(X)=\sup_{\mu\in C}\langle\mu,X\rangle\in(-\infty,\infty],\qquad X\in\Linf,
        \end{equation*}
        is adapted law invariant.
    \end{enumerate}
\end{definition}

For $N=1$, $X\simad\tilde X$ means that $X$ and $\tilde X$ have the same law, and these are the notions of law invariance of \cite[Sections~2.1 and~4]{JST06}; for (3) see \cite[Lemma~A.5]{JST06}.
Since $X\simad\tilde X$ implies that $X$ and $\tilde X$ have the same law, law invariant functions and sets are adapted law invariant, and for them our results contain those of \cite{JST06} on the cube.

\subsection{Adapted automorphisms}
To exploit the adapted law invariance of a set $D\subset\Linf(U_N)$, we will use the fact that $X\simad\tilde X$ if and only if $\tilde X= X \circ T$ where $T$ is an adapted automorphism of $[0,1]^N$. The adapted automorphisms replace the measure preserving transformations of the law invariant case.
\begin{definition}\label{def:aut}
    Let $t\ge1$.
    A Borel map $T\colon[0,1]^t\to[0,1]^t$ is adapted if it is triangular, that is, of the form
    \begin{equation*}
        T(x_1,\dots,x_t)=\big(T_1(x_1),\,T_2(x_1,x_2),\,\dots,\,T_t(x_1,\dots,x_t)\big).
    \end{equation*}
    An adapted automorphism of $[0,1]^t$ is an adapted Borel map $T$ with $T_\sharp\lambda^{\otimes t}=\lambda^{\otimes t}$ which has an adapted inverse up to null sets. That is, there is an adapted Borel map $S$ with $S\circ T=\mathrm{id}$ and $T\circ S=\mathrm{id}$ $\lambda^{\otimes t}$-a.e.
\end{definition}
We recall below \cite[Lemma~6.1]{BPS25}, which states that adapted law invariant sets and functions on $\Linf(U_N)$ are invariant under adapted automorphisms. So is the support function $\Phi_C$ of an adapted law invariant set $C\subset\Ldual$.
\begin{lemma}[{\cite[Lemma~6.1]{BPS25}}]\label{lem:aut-ad}
    If $T$ is an adapted automorphism of $[0,1]^N$ and $X\in\Linf(U_N)$, then $X\circ T\simad X$. In particular, adapted law invariant sets $D\subset\Linf(U_N)$ are invariant under adapted automorphisms.
\end{lemma}

\subsection{Adapted grids}

\begin{figure}[t]
\centering
\begin{tikzpicture}[scale=3.6,font=\small]
  \begin{scope}
    \fill[orange!25] (0,0) rectangle (1,0.5);
    \fill[teal!20] (0,0.5) rectangle (1,1);
    \draw[thin] (0,0.5) -- (1,0.5);
    \draw[thick] (1/3,0) -- (1/3,1);
    \draw[thick] (2/3,0) -- (2/3,1);
    \draw (0,0) rectangle (1,1);
    \draw[|-|] (0,-0.07) -- node[below] {$J_1$} (1/3,-0.07);
    \draw[-|] (1/3,-0.07) -- node[below] {$J_2$} (2/3,-0.07);
    \draw[-|] (2/3,-0.07) -- node[below] {$J_3$} (1,-0.07);
    \draw[|-|] (1.06,0) -- node[right] {$I_1$} (1.06,0.5);
    \draw[-|] (1.06,0.5) -- node[right] {$I_2$} (1.06,1);
    \node[left] at (-0.02,0.5) {$x_2$};
    \node at (0.5,1.09) {$\mathcal I_1\otimes\mathcal I_2$};
  \end{scope}
  \draw[->,thick] (1.32,0.5) -- node[above] {$\Phi^{-1}$} (1.62,0.5);
  \begin{scope}[shift={(1.75,0)}]
    \fill[teal!20] (0,0) rectangle (1,1);
    \fill[orange!25] plot[domain=0:1/3,samples=40] (\x,{0.25+0.12*sin(9*\x r)}) -- plot[domain=1/3:0,samples=40] (\x,{0.75+0.12*sin(9*\x r)}) -- cycle;
    \fill[orange!25] plot[domain=1/3:2/3,samples=40] (\x,{0.30+0.10*cos(12*\x r)}) -- plot[domain=2/3:1/3,samples=40] (\x,{0.80+0.10*cos(12*\x r)}) -- cycle;
    \fill[orange!25] plot[domain=2/3:1,samples=40] (\x,{0.12+0.10*sin(14*\x r)}) -- plot[domain=1:2/3,samples=40] (\x,{0.62+0.10*sin(14*\x r)}) -- cycle;
    \foreach \c in {0.25,0.75} \draw[thin] plot[domain=0:1/3,samples=40] (\x,{\c+0.12*sin(9*\x r)});
    \foreach \c in {0.30,0.80} \draw[thin] plot[domain=1/3:2/3,samples=40] (\x,{\c+0.10*cos(12*\x r)});
    \foreach \c in {0.12,0.62} \draw[thin] plot[domain=2/3:1,samples=40] (\x,{\c+0.10*sin(14*\x r)});
    \draw[thick] (1/3,0) -- (1/3,1);
    \draw[thick] (2/3,0) -- (2/3,1);
    \draw (0,0) rectangle (1,1);
    \draw[|-|] (0,-0.07) -- node[below] {$J_1$} (1/3,-0.07);
    \draw[-|] (1/3,-0.07) -- node[below] {$J_2$} (2/3,-0.07);
    \draw[-|] (2/3,-0.07) -- node[below] {$J_3$} (1,-0.07);
    \node at (0.5,1.09) {$\Pi$};
  \end{scope}
\end{tikzpicture}
\caption{An adapted grid $\Pi$ of $[0,1]^2$, with $\mathcal I_1=\{J_1,J_2,J_3\}$ and $\mathcal I_2=\{I_1,I_2\}$. The adapted automorphism $\Phi^{-1}(x_1,x_2)=(x_1,\varphi_{x_1}(x_2))$ rearranges the second coordinate by a measure preserving bijection $\varphi_{x_1}$ of $[0,1]$ depending on $x_1$. The image of $[0,1]\times I_j$ is a slice whose fibres have measure $\lambda(I_j)$ above every $x_1$ (orange and teal for $j=1,2$); its fibres need not be intervals.}
\label{fig:grid}
\end{figure}
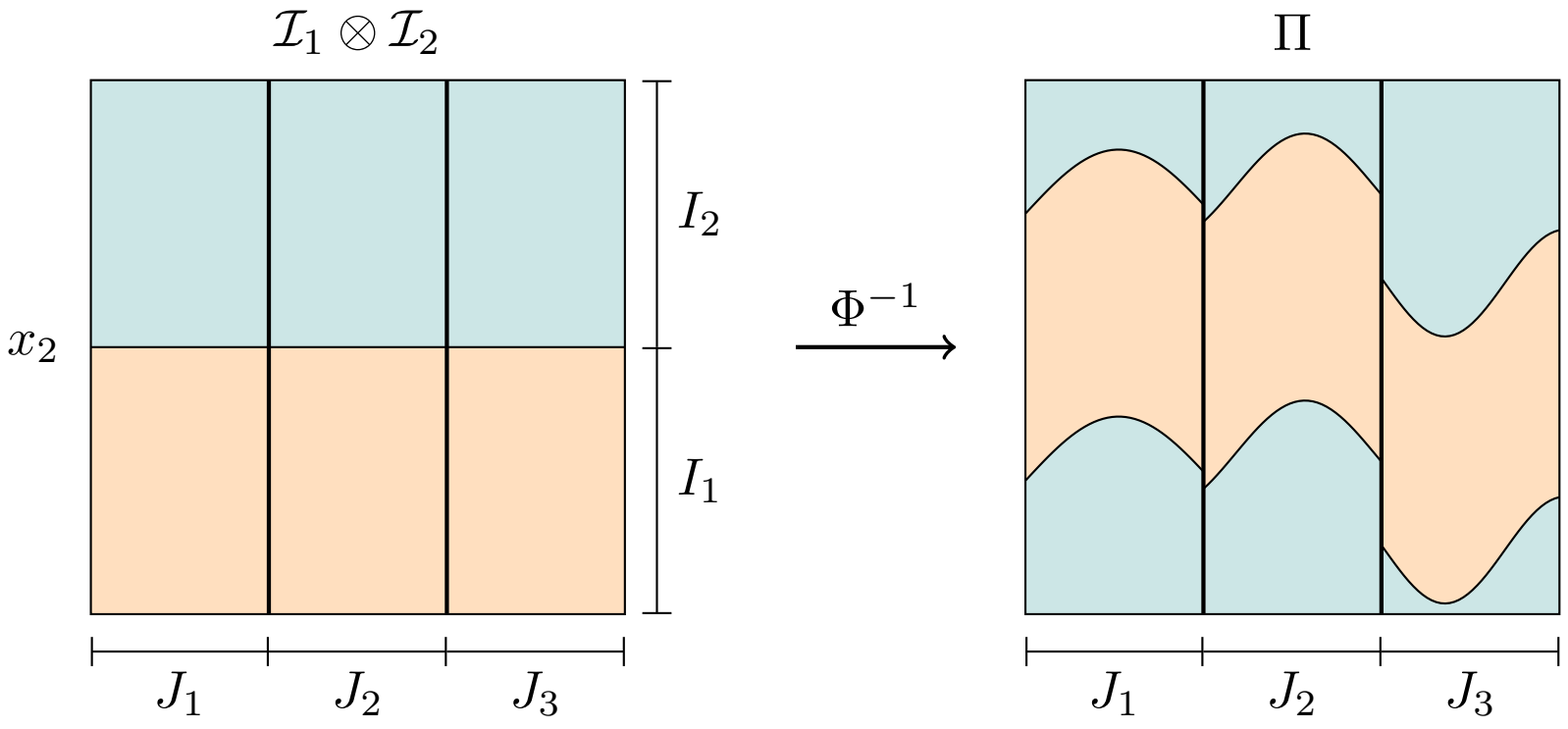

In the proof of the main results we will use the fact that conditional expectations with respect to well-chosen finite $\sigma$-algebras, which we call adapted grids, remain in the adapted law invariant set.
Up to an adapted automorphism, they are partitions of $[0,1]^N$ into boxes; see \cref{fig:grid}.
\begin{definition}\label{def:grid}
    A finite Borel partition $\Pi$ of $[0,1]^N$ is an \emph{adapted grid} if there are an adapted automorphism $\Phi$ of $[0,1]^N$ and partitions $\mathcal I_1,\dots,\mathcal I_N$ of $[0,1]$ such that, the elements of $\mathcal{I}_i$ are disjoint intervals of the same length, and:
    \begin{equation*}
        \sigma(\Pi)=\Phi^{-1}\big(\sigma(\mathcal I_1)\otimes\cdots\otimes\sigma(\mathcal I_N)\big),\quad\text{that is,}\quad \Pi=\big\{\Phi^{-1}(I_1\times\cdots\times I_N):I_t\in\mathcal I_t\big\}.
    \end{equation*}
\end{definition}

In \cref{fig:grid}, $N=2$, $\mathcal I_1=\{J_1,J_2,J_3\}$, $\mathcal I_2=\{I_1,I_2\}$, and $\Phi$ acts only on the second coordinate.
Adapted grids can be constructed naturally by induction as we will do in \cref{sec:approx}. Given an adapted grid $\bar\Pi$ of $[0,1]^{N-1}$, an adapted grid of $[0,1]^N$ is obtained by cutting $[0,1]^N$ into $m$ slices, that is, Borel sets whose fibres above every $x\in[0,1]^{N-1}$ have measure $\frac1m$, and intersecting them with the sets $\bar P\times[0,1]$, $\bar P\in\bar\Pi$. The following lemma formalizes this construction.

\begin{lemma}\label{lem:slices}
    Let $N\ge1$, let $\bar\Pi$ be an adapted grid of $[0,1]^{N-1}$, where we denote by $\bar P$ the atoms of $\bar\Pi$, and let $S_1,\dots,S_m$ be a Borel partition of $[0,1]^N$ with $\lambda(S_j^x)=\frac1m$, where $S_j^x=\{y \in [0,1]: (x,y) \in S_j\}$, for all $x\in[0,1]^{N-1}$ and $1\le j\le m$.
    Then the nonempty sets $(\bar P\times[0,1])\cap S_j$, $\bar P\in\bar\Pi$, $1\le j\le m$, form an adapted grid of $[0,1]^N$.
    We say that $\bar\Pi$ is the base of this adapted grid, and that the sets $S_j$ are its slices.
\end{lemma}

\begin{proof}
    Let $\bar\Phi$ and $\mathcal I_1,\dots,\mathcal I_{N-1}$ be as in \cref{def:grid} for $\bar\Pi$, and let $K_j=\big[\frac{j-1}m,\frac jm\big)$.
    For $x\in[0,1]^{N-1}$ and $y\in S_j^x$, let $\varphi_x(y)=\frac{j-1}m+\lambda(S_j^x\cap[0,y])$.
    Since $\lambda(S_j^x)=\frac1m$, the map $\varphi_x$ preserves $\lambda$ and maps $S_j^x$ onto $K_j$, for every $x$.
    Hence $\Psi(x,y)=(\bar\Phi(x),\varphi_x(y))$ is an adapted automorphism of $[0,1]^N$ which maps $(\bar P\times[0,1])\cap S_j$ onto $\bar\Phi(\bar P)\times K_j$, and $\Psi$ together with $\mathcal I_1,\dots,\mathcal I_{N-1}$ and $\{K_1,\dots,K_m\}$ satisfies \cref{def:grid}.
\end{proof}

\section{Main results}\label{sec:results}

Throughout this section, $\Linf=\Linf(U_N)$ and $\Ldual=\Linf(U_N)^\ast$. All results follow, as in \cite[Section~4]{JST06}, from two ingredients proved in \cref{sec:stability,sec:approx}: convex, norm closed, adapted law invariant sets are stable under conditional expectations onto adapted grids (\cref{prop:cond-exp}), and every $\mu\in\Ldual$ is approximated by its conditional expectations onto adapted grids (\cref{cor:approx}). Admitting these two theorems we can quickly obtain our desired conclusion.

\begin{theorem}\label{thm:dense}
    Let $C\subset\Ldual$ be convex, weak$^\ast$ closed and adapted law invariant. Then $C\cap L^1$ is weak$^\ast$ dense in $C$.
\end{theorem}

\begin{proof}
    Let $\mu\in C$. Since $C\cap L^1$ is convex and the weak$^\ast$ dual of $\Ldual$ is $\Linf$, by the Hahn--Banach theorem it suffices to find, for every $X\in\Linf$ and $\eps>0$, some $\nu\in C\cap L^1$ with $\langle\nu,X\rangle\ge\langle\mu,X\rangle-\eps$. By \cref{cor:approx} there is an adapted grid $\cG$ with $\langle\mu,\E[X\mid\cG]\rangle\ge\langle\mu,X\rangle-\eps$. Set $\nu=\E[\mu\mid\cG]\in L^1$, so that $\langle\nu,X\rangle=\langle\mu,\E[X\mid\cG]\rangle\ge\langle\mu,X\rangle-\eps$ by \eqref{eq:cond-exp-dual}.

    It remains to show that $\nu\in C$. Since $C$ is weak$^\ast$ closed and convex, by the Hahn--Banach theorem again it suffices to show that $\langle\nu,Z\rangle\le\Phi_C(Z)$ for every $Z\in\Linf$ with $\Phi_C(Z)<\infty$. The support function $\Phi_C$ is convex and norm lower semicontinuous, being a supremum of norm continuous linear functionals, and it is adapted law invariant. Its sublevel set $\{\Phi_C\le\Phi_C(Z)\}$ is therefore convex, norm closed and adapted law invariant, and it contains $Z$. By \cref{prop:cond-exp} it contains $\E[Z\mid\cG]$, and since $\mu\in C$,
    \begin{equation*}
        \langle\nu,Z\rangle=\langle\mu,\E[Z\mid\cG]\rangle\le\Phi_C(\E[Z\mid\cG])\le\Phi_C(Z).\qedhere
    \end{equation*}
\end{proof}

The dual form of \cref{thm:dense} is the analogue of \cite[Remark~4.4]{JST06}, and it follows from the same two ingredients.

\begin{corollary}\label{cor:closed}
    Let $D\subset\Linf$ be convex, norm closed and adapted law invariant. Then $D$ is $\sigma(\Linf,L^1)$-closed.
\end{corollary}

\begin{proof}
    We may assume $D\neq\emptyset$. Let $X_0\in\Linf\setminus D$. By the Hahn--Banach theorem in the Banach space $\Linf$ there is $\mu\in\Ldual$ with
    \begin{equation*}
        \langle\mu,X_0\rangle>a=\sup_{X\in D}\langle\mu,X\rangle .
    \end{equation*}
    By \cref{cor:approx} there is an adapted grid $\cG$ with $\langle\mu,\E[X_0\mid\cG]\rangle>a$. Put $Y=\E[\mu\mid\cG]\in L^1$. Then $\E[YX_0]=\langle\mu,\E[X_0\mid\cG]\rangle>a$, while $\E[YX]=\langle\mu,\E[X\mid\cG]\rangle\le a$ for every $X\in D$, because $\E[X\mid\cG]\in D$ by \cref{prop:cond-exp}. Thus $Y\in L^1$ strictly separates $X_0$ from $D$, and $X_0$ is not in the $\sigma(\Linf,L^1)$-closure of $D$.
\end{proof}

We use the loss convention of \cite{BPS26}.
A map $R\colon\Linf\to\R$ has the Fatou property if $R(X)\le\liminf_nR(X_n)$ whenever $X_n\to X$ a.s.\ and $\sup_n\|X_n\|_\infty<\infty$ \cite[Definition~2.2]{BPS26}.

\begin{corollary}\label{cor:fatou}
    Let $R\colon\Linf\to\R$ be
    \begin{enumerate}
        \item monotone: $R(X)\le R(Y)$ whenever $X\le Y$;
        \item cash additive: $R(X+m)=R(X)+m$ for all $m\in\R$;
        \item convex;
        \item adapted law invariant.
    \end{enumerate}
    Then $R$ has the Fatou property.
\end{corollary}

\begin{proof}
    By (1) and (2), $R(X)\le R(X'+\|X-X'\|_\infty)=R(X')+\|X-X'\|_\infty$, so $|R(X)-R(X')|\le\|X-X'\|_\infty$ and $R$ is norm continuous.
    For $c\in\R$, the set $\{R\le c\}$ is therefore norm closed, and it is convex by (3) and adapted law invariant by (4), hence $\sigma(\Linf,L^1)$-closed by \cref{cor:closed}.
    If $X_n\to X$ a.s.\ with a common bound, then $\E[X_nY]\to\E[XY]$ for every $Y\in L^1$ by dominated convergence, so $X_n\to X$ in $\sigma(\Linf,L^1)$ and $R(X)\le\liminf_nR(X_n)$.
\end{proof}

The characterization of time consistent, adapted law invariant dynamic risk measures \cite[Theorem~2.12]{BPS26} and their adapted Kusuoka representation \cite[Corollary~2.16]{BPS26} assume that the initial risk measure $R_0$ has the Fatou property. \Cref{cor:fatou} removes that assumption, hence the following representation obtained in \cite{BPS26} holds automatically for all convex dynamic risk measures.

\begin{proposition}\label{prop:dynamic}
    Let $R=(R_t)_{t=0}^N$ be a relevant, time consistent, convex dynamic risk measure on $U_N$ in the sense of \cite[Definitions~2.3 and~2.4]{BPS26}, and assume that $R_0$ is adapted law invariant.
    Then:
    \begin{enumerate}
        \item every $R_t$, and in particular every one-step map $S_t=R_t|_{\Linf(\cF_{t+1})}$, has the Fatou property;
        \item there are unique relevant, convex, law invariant static risk measures $\rho_t\colon\cP_b(\R)\to\R$ with the Fatou property, $t=0,\dots,N-1$, such that
        \begin{equation*}
            R_N(X)=X,\qquad R_t(X)=\rho_t\big(\mathcal L(R_{t+1}(X)\mid\cF_t)\big),\quad t=N-1,\dots,0.
        \end{equation*}
    \end{enumerate}
\end{proposition}

\begin{proof}
    Since $R$ is convex, $R_0$ is convex, so by \cref{cor:fatou} it has the Fatou property, and \cite[Lemma~3.2 and Theorem~2.12]{BPS26} give (1) and (2).
\end{proof}

\section{Conditional expectations onto adapted grids}\label{sec:stability}

In this section, for $q\ge1$, we work on $\Linf([0,1]^N;\R^q)$. An adapted automorphism $T$ is said to preserve a finite partition $\Pi$ if $1_\Gamma\circ T=1_\Gamma$ a.e.\ for every $\Gamma\in\Pi$. For $N\ge1$ we write the points of $[0,1]^N=[0,1]^{N-1}\times[0,1]$ as $(x,y)$, and $p$ is the projection onto $[0,1]^{N-1}$. In \cite{JST06}, the proof of the Fatou property hinged on the fact that conditional expectations onto finite $\sigma$-algebras stayed inside convex, law invariant, norm closed sets. In the adapted setting such a result is no longer true for general finite sub-$\sigma$-algebras of $[0,1]^N$. However, if the $\sigma$-algebra is generated by an adapted grid, then the conditional expectation remains in the set. This is the object of the following proposition. The proof will hinge on an induction argument where going from $[0,1]^N$ to $[0,1]^{N-1}$ comes at the cost of increasing the dimension of the ambient space, which is why we introduce the dimension $q$.

\begin{proposition}\label{prop:cond-exp}
    Let $q\ge1$, let $\Pi$ be an adapted grid of $[0,1]^N$, and let $D\subset\Linf([0,1]^N;\R^q)$ be convex and norm closed, with $X\circ T\in D$ for every $X\in D$ and every adapted automorphism $T$ of $[0,1]^N$ preserving $\Pi$. Then $\E[X\mid\Pi]\in D$ for every $X\in D$.
    In particular, if $D\subset\Linf(U_N)$ is convex, norm closed and adapted law invariant, then $\E[X\mid\Pi]\in D$ for every $X\in D$.
\end{proposition}

For $N=1$ and $q=1$ this is what Steps~1 and~2 of the proof of \cite[Lemma~4.2]{JST06} establish for finite $\sigma$-algebras. The second statement follows from the first by \cref{lem:aut-ad}. The proof of the first statement is an induction on $N$ for every $q$. In the inductive step, $D$ is replaced by a set of vector-valued functions on $[0,1]^{N-1}$. Before proving \cref{prop:cond-exp}, we show preliminary results. The core mechanism allowing to replace the random vector by a conditional expectation is an application of \cite[Lemma~4.2]{JST06} on each fibre, which will give an averaging over the last coordinate. This is the content of the following lemma.

\begin{lemma}\label{lem:inner}
    Let $N\ge1$, and let $\Pi$ and $D$ be as in \cref{prop:cond-exp}.
    Then $\E[X\mid\cF_{N-1}\vee\Pi]\in D$ for every $X\in D$.
\end{lemma}

\begin{proof}
    By definition of adapted grids, after replacing $\Pi$, $D$ and $X$ by their images under an adapted automorphism, we may assume without loss of generality that $\Pi=\{I_1\times\cdots\times I_N:I_t\in\mathcal I_t\}$ for partitions $\mathcal I_1,\dots,\mathcal I_N$ of $[0,1]$ into finitely many intervals.
    With $\bar\Pi=\{I_1\times\cdots\times I_{N-1}:I_t\in\mathcal I_t\}$ and $\mathcal I=\mathcal I_N$, this reads
    \begin{equation*}
        \Pi=\big\{\bar P\times I:\bar P\in\bar\Pi,\ I\in\mathcal I\big\}.
    \end{equation*}
    Then
    \begin{equation}\label{eq:inner-product}
        \E[X\mid\cF_{N-1}\vee\Pi](x,y)=\fint_IX(x,\cdot)\dd\lambda\qquad\text{for }x\in[0,1]^{N-1},\ y\in I\in\mathcal I .
    \end{equation}
    Let $\eps>0$ and $K=\|X\|_\infty$.
    Step~1 of the proof of \cite[Lemma~4.2]{JST06} shows that there is $n$, depending only on $\eps$, $K$ and $q$, with the following property: for every interval $I$ and every Borel $f\colon I\to\R^q$ with $|f|\le K$, there are measure preserving bijections $\tau^1,\dots,\tau^n$ of $I$, defined up to null sets, such that
    \begin{equation*}
        \Big|\frac1n\sum_{i=1}^nf\circ\tau^i-\fint_If\dd\lambda\Big|\le\eps\quad\text{on }I .
    \end{equation*}
    Indeed, with $\delta=\eps/(1+2K)$, the $\tau^i$ are induced by the $n=L!$ permutations of a partition of $I$ into $L$ sets of equal measure, on all but at most $\delta L$ of which $f$ oscillates by at most $\delta$.
    For every $x$, we apply this to $f=X(x,\cdot)$ on each interval $I\in\mathcal I$, with the same $n$, and obtain measure preserving bijections $\tau^1_x,\dots,\tau^n_x$ of $[0,1]$ that map each $I\in\mathcal I$ onto itself; they can be chosen measurably in $x$.
    The maps $S_i(x,y)=(x,\tau^i_x(y))$ are then adapted automorphisms preserving $\Pi$, with inverses $(x,y)\mapsto(x,(\tau^i_x)^{-1}(y))$.
    Hence $\frac1n\sum_iX\circ S_i\in D$, and by \eqref{eq:inner-product} it is within $\eps$ of $\E[X\mid\cF_{N-1}\vee\Pi]$ in $\Linf$.
    Since $D$ is closed and $\eps>0$ is arbitrary, $\E[X\mid\cF_{N-1}\vee\Pi]\in D$.
\end{proof}

\begin{proof}[Proof of \cref{prop:cond-exp}]
    We prove the result by induction on $N$, for all $q$ simultaneously.
    For $N=0$ the grid is trivial and $\E[X\mid\Pi]=X$.

    Let $N\ge1$, and assume the result holds on $[0,1]^{N-1}$ in every dimension $q$.
    Let $\Pi$, $D$ be as in the statement, and let $X\in D$.
    As in the proof of \cref{lem:inner}, we may assume without loss of generality that $\Pi=\{\bar P\times I:\bar P\in\bar\Pi,\ I\in\mathcal I\}$, where $\bar\Pi$ is a product of partitions of $[0,1]$ into finitely many intervals, hence an adapted grid of $[0,1]^{N-1}$, and $\mathcal I$ is a partition of $[0,1]$ into finitely many intervals.
    For $I\in\mathcal I$, let $e_I(x)=\fint_IX(x,\cdot)\dd\lambda$.
    Then $e=(e_I)_{I\in\mathcal I}$ is bounded by $\|X\|_\infty$, and by \eqref{eq:inner-product} and \cref{lem:inner},
    \begin{equation*}
        \E[X\mid\cF_{N-1}\vee\Pi]=\sum_{I\in\mathcal I}(e_I\circ p)\,(1_I\circ\pi_N)\in D .
    \end{equation*}
    Since the atoms of $\Pi$ are the products $\bar P\times I$, we have
    \begin{equation*}
        \E[X\mid\Pi]=\sum_{I\in\mathcal I}\big(\E[e_I\mid\bar\Pi]\circ p\big)\,(1_I\circ\pi_N).
    \end{equation*}
    It remains to show that $\E[e\mid\bar\Pi]$ belongs to
    \begin{equation*}
        \bar D=\Big\{g\in\Linf\big([0,1]^{N-1};(\R^q)^{\mathcal I}\big):\sum_{I\in\mathcal I}(g_I\circ p)\,(1_I\circ\pi_N)\in D\Big\}.
    \end{equation*}
    The map $g\mapsto\sum_{I\in\mathcal I}(g_I\circ p)\,(1_I\circ\pi_N)$ is linear and $1$-Lipschitz, so $\bar D$ is convex and norm closed, and it contains $e$.
    By the induction hypothesis in dimension $q|\mathcal I|$, it suffices to check that $g\circ\bar T\in\bar D$ for every $g\in\bar D$ and every adapted automorphism $\bar T$ of $[0,1]^{N-1}$ preserving $\bar\Pi$.
    The map $T(x,y)=(\bar T(x),y)$ is an adapted automorphism, it preserves $\Pi$ because $\bar T$ preserves $\bar\Pi$, and
    \begin{equation*}
        \Big(\sum_{I\in\mathcal I}(g_I\circ p)\,(1_I\circ\pi_N)\Big)\circ T=\sum_{I\in\mathcal I}(g_I\circ\bar T\circ p)\,(1_I\circ\pi_N).
    \end{equation*}
    For $g\in\bar D$ the left-hand side lies in $D$, so $g\circ\bar T\in\bar D$.
\end{proof}

\section{Approximation by adapted grids}\label{sec:approx}

In this section $N\ge1$ is arbitrary and $\Linf=\Linf(U_N)$. As in \cref{sec:stability}, we write the points of $[0,1]^N$ as $(x,y)$ with $x\in[0,1]^{N-1}$, and $p$ is the projection onto $[0,1]^{N-1}$. The following result shows that any partition of $[0,1]^N$ can be approximated by an adapted grid from the point of view of a fixed measure of $\Ldual_+$.

\begin{proposition}\label{prop:approx}
    Let $\cA$ be a finite Borel partition of $[0,1]^N$, $\nu\in\Ldual_+$ and $\eps>0$. There is an adapted grid $\Pi$ of $[0,1]^N$ with
    \begin{equation}\label{eq:approx}
        \langle\nu,\sum_{A\in\cA}1_A\big(1-\E[1_A\mid\Pi]\big)\rangle\leq\eps .
    \end{equation}
\end{proposition}
Before proving \cref{prop:approx}, we show how it implies the approximation result used in \cref{sec:results}.

\begin{corollary}\label{cor:approx}
    Let $\mu\in\Linf(U_N;\R^q)^\ast$, $X\in\Linf(U_N;\R^q)$ and $\eps>0$. There is an adapted grid $\cG$ such that
    \begin{equation*}
        \big|\langle\mu-\E[\mu\mid\cG],X\rangle\big|=\big|\langle\mu,X-\E[X\mid\cG]\rangle\big|\le\eps .
    \end{equation*}
\end{corollary}

\begin{proof}
    If $X=0$, there is nothing to prove. Let $K=\Vert X\Vert_\infty$ and $\delta>0$. There are a finite Borel partition $\cA=(A_i)_i$ and a simple function $X^0=\sum_i a_{i}1_{A_i}$ with $\vert a_{i}\vert\le K$ and $\Vert X-X^0\Vert_\infty\le\delta$. Let $\Pi$ be the adapted grid given by \cref{prop:approx} for the measure $\nu = \vert \mu \vert$ and tolerance $\frac{\eps}{4K}$. Since $0\le\E[1_{A_i}\mid\Pi]\le 1$ and $\sum_i\E[1_{A_i}\mid\Pi]=1$, on each $A_j$ we have
    \begin{equation*}
        \sum_i\big\vert 1_{A_i}-\E[1_{A_i}\mid\Pi]\big\vert
        = \big(1-\E[1_{A_j}\mid\Pi]\big)+\sum_{i\neq j}\E[1_{A_i}\mid\Pi]
        = 2\big(1-\E[1_{A_j}\mid\Pi]\big).
    \end{equation*}
    Hence
    \begin{align*}
        \vert \langle \mu - \E[\mu\mid\Pi],X\rangle\vert
        &\le \vert \langle \mu - \E[\mu\mid\Pi],X-X^0\rangle\vert + \vert \langle \mu - \E[\mu\mid\Pi],X^0\rangle\vert\\
        &\le 2\delta\Vert \mu\Vert + \vert \langle \mu,X^0-\E[X^0\mid\Pi]\rangle\vert\\
        &\le 2\delta\Vert \mu\Vert + \sum_i\vert a_{i}\vert\,\langle \vert\mu\vert,\vert 1_{A_i}-\E[1_{A_i}\mid\Pi]\vert\rangle\\
        &= 2\delta\Vert \mu\Vert + K\Big\langle \vert\mu\vert,\sum_i\big\vert 1_{A_i}-\E[1_{A_i}\mid\Pi]\big\vert\Big\rangle\\
        &= 2\delta\Vert \mu\Vert + 2K\big\langle \vert\mu\vert,\sum_j1_{A_j}\big(1-\E[1_{A_j}\mid\Pi]\big)\big\rangle\\
        &\le 2\delta\Vert \mu\Vert + 2K\frac{\eps}{4K} \leq 2\delta\Vert \mu\Vert + \frac{\eps}{2}.
    \end{align*}
    Choosing $\delta$ with $2\delta\Vert\mu\Vert\le\eps/2$ at the start gives the claim.
\end{proof}

\subsection{Proof of \texorpdfstring{\cref{prop:approx}}{the approximation theorem}}\label{sec:one-scale}

The proof is an induction on $N$. The adapted grid over $[0,1]^{N-1}$ given by the induction hypothesis will be extended to an adapted grid of $[0,1]^N$ by cutting $[0,1]^N$ into slices, that is, sets whose fibres all have the same measure; by \cref{lem:slices}, the new partition is an adapted grid. The slices will be chosen so as to cover as much as possible the atoms of $\cA$.

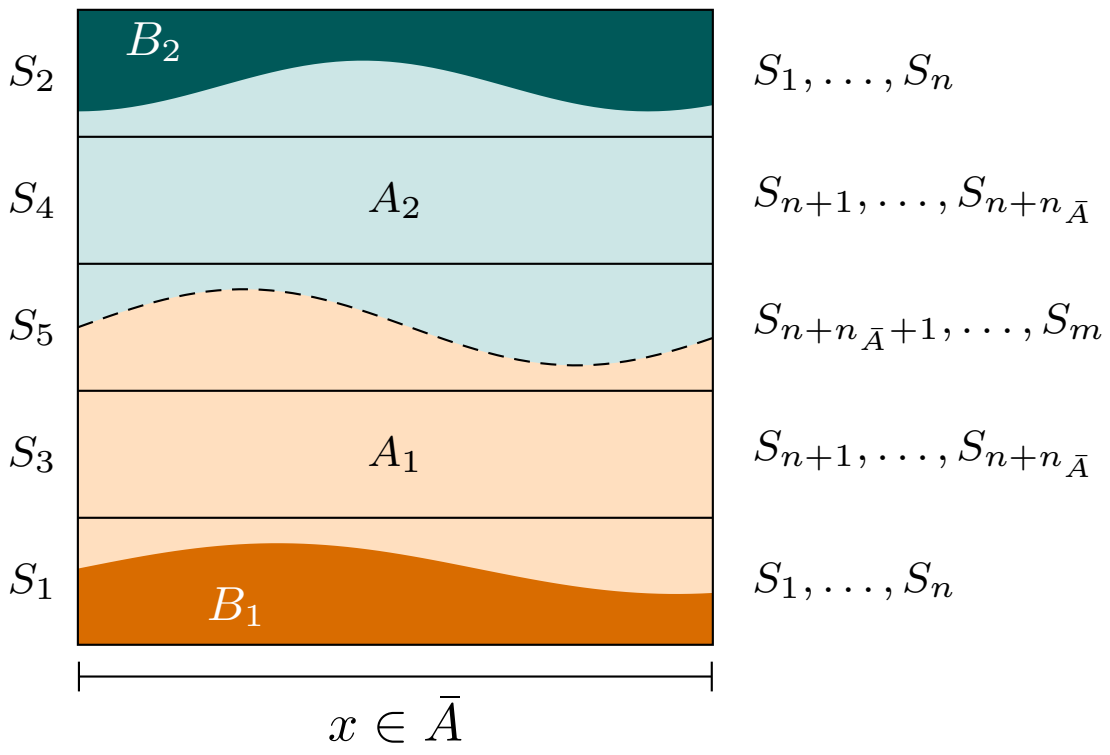
\begin{figure}[t]
\centering
\begin{tikzpicture}[xscale=4.2,yscale=4.2,font=\small]
  \fill[orange!25] (0,0) rectangle (1,0.4);
  \fill[teal!20] (0,0.6) rectangle (1,1);
  \fill[teal!20] (0,0.4) rectangle (1,0.6);
  \fill[orange!25] plot[domain=0:1,samples=60] (\x,{0.5+0.06*sin(6*\x r)}) -- (1,0.4) -- (0,0.4) -- cycle;
  \draw[densely dashed] plot[domain=0:1,samples=60] (\x,{0.5+0.06*sin(6*\x r)});
  \fill[orange!85!black] plot[domain=0:1,samples=60] (\x,{0.12+0.04*sin(5*\x r)}) -- (1,0) -- (0,0) -- cycle;
  \fill[teal!70!black] plot[domain=0:1,samples=60] (\x,{0.88-0.04*cos(7*\x r)}) -- (1,1) -- (0,1) -- cycle;
  \foreach \y in {0.2,0.4,0.6,0.8} \draw[thin] (0,\y) -- (1,\y);
  \draw (0,0) rectangle (1,1);
  \node[left,font=\scriptsize] at (0,0.1) {$S_1$};
  \node[left,font=\scriptsize] at (0,0.3) {$S_3$};
  \node[left,font=\scriptsize] at (0,0.5) {$S_5$};
  \node[left,font=\scriptsize] at (0,0.7) {$S_4$};
  \node[left,font=\scriptsize] at (0,0.9) {$S_2$};
  \node[white,font=\footnotesize] at (0.25,0.06) {$B_1$};
  \node[white,font=\footnotesize] at (0.12,0.95) {$B_2$};
  \node[font=\scriptsize] at (0.5,0.3) {$A_1$};
  \node[font=\scriptsize] at (0.5,0.7) {$A_2$};
  \node[right,font=\scriptsize] at (1.03,0.1) {$S_1,\dots,S_n$};
  \node[right,font=\scriptsize] at (1.03,0.3) {$S_{n+1},\dots,S_{n+n_{\bar A}}$};
  \node[right,font=\scriptsize] at (1.03,0.5) {$S_{n+n_{\bar A}+1},\dots,S_m$};
  \node[right,font=\scriptsize] at (1.03,0.7) {$S_{n+1},\dots,S_{n+n_{\bar A}}$};
  \node[right,font=\scriptsize] at (1.03,0.9) {$S_1,\dots,S_n$};
  \draw[|-|] (0,-0.05) -- node[below] {$x\in\bar A$} (1,-0.05);
\end{tikzpicture}

\caption{A schematic view of the slices of \cref{lem:slicing} above an atom $\bar A$ of $\bar\cA$, for $n=2$ and $m=5$, with $n_{\bar A}=2$; on the right, the group of slices to which each slice belongs. Each fibre is drawn after a measure preserving rearrangement, so that every slice appears as a horizontal band of height $\frac1m$.}
\label{fig:slicing}
\end{figure}

In the rest of this subsection, $N\ge1$, $\cA=(A_i)_{i=1}^n$ is a Borel partition of $[0,1]^N$ . We set $\alpha_i(x)=\lambda(A_i^x)$ for $x\in[0,1]^{N-1}$, so that $\sum_i\alpha_i=1$. For $k \geq 1$ an integer, let $\bar\cA$ be the partition of $[0,1]^{N-1}$ formed by the atoms of the finite $\sigma$-algebra generated by
\begin{equation*}
    \{\alpha_i>0\}\quad\text{and}\quad\big\{\alpha_i\in\big[\tfrac lk,\tfrac{l+1}k\big)\big\},\qquad 1\le i\le n,\ 0\le l<k .
\end{equation*}
Thus, on $\bar A\in\bar\cA$ and for every $i$, the function $\alpha_i$ is either  zero everywhere or positive everywhere, and $\lfloor k\alpha_i\rfloor$ is constant. Given an integer $m\ge nk$, we will cut $[0,1]^N$ into $m$ slices, whose fibres all have measure $\frac1m$. There are three types of slices: the first is where the $\nu$ mass lies within $A_i$; the second is contained in an atom of $\cA$, thus creating no error; the third is what is left over, which has small $\nu$ mass. \cref{fig:slicing} illustrates how each slice is constructed.

 The following lemma constructs the slices, given the sets $B_i$ where the $\nu$ mass lies. For now the $B_i$ are arbitrary Borel sets with small fibres, in the next lemma they will be defined with the appropriate properties.

\begin{lemma}\label{lem:slicing}
    Let $m\ge nk$ be a multiple of $k$, let $\bar A\in\bar\cA$, and let $B_i\subset A_i$, $1\le i\le n$, be Borel with $\lambda(B_i^x)\le\frac1m$ for all $x$. For each $i$, let $d_i$ be the value of $\lfloor k\alpha_i\rfloor$ on $\bar A$, and let
    \begin{equation*}
        n_{\bar A}=\frac mk\sum_{i=1}^n(d_i-1)^+ .
    \end{equation*}
    Then $n+n_{\bar A}\le m$, and there is a Borel partition of $\bar A\times[0,1]$ into slices $(S_j)_{j=1}^m$ with $\lambda(S_j^x)=\frac1m$ for all $j$ and all $x\in\bar A$, satisfying the following properties:
    \begin{enumerate}
        \item[(i)] for $j \in \{1,\ldots n\}$, $B_j\cap(\bar A\times[0,1])\subset S_j$ and $\lambda(S_j^x\cap A_j^x)=\alpha_j(x)\wedge\frac1m$ for all $x\in\bar A$;
        \item[(ii)] for $j \in \{n+1,\ldots, n+n_{\bar A}\}$, there is $i \in \{1,\ldots,n\}$ such that $S_j\cap (\bar A \times [0,1]) \subset A_i$;
        \item[(iii)] for $j \in \{n+n_{\bar A}+1,\ldots, m\}$, $\lambda(S_j\cap B_i)=0$ for all $i$.
    \end{enumerate}
\end{lemma}

\begin{proof}

    Let $d_i$ be the value of $\lfloor k\alpha_i\rfloor$ on $\bar A$, so that $\frac{d_i}k\le\alpha_i<\frac{d_i+1}k$, and let $r_i=(d_i-1)^+$. If $d_i\ge1$, then $\alpha_i\ge\frac1k\ge\frac1m$ and $\frac{r_i}k=\frac{d_i}k-\frac1k\le\alpha_i-\frac1k$; if $d_i=0$, then $r_i=0$. Hence
    \begin{equation}\label{eq:count}
        \frac{r_i}k\le\alpha_i-\alpha_i\wedge\frac1m\quad\text{for each }i,\qquad
        \sum_i\frac{r_i}k\le\sum_{i:d_i\ge1}\Big(\alpha_i-\frac1k\Big)\le1-\frac1k\le1-\frac nm .
    \end{equation}
    For $i \in \{1,\ldots,n\}$, first enlarge $B_i\cap(\bar A\times[0,1])$ inside $A_i$ to a set $D_i$ with fibres of measure $\alpha_i\wedge\frac1m$; this is possible because $\lambda(B_i^x)\le\alpha_i(x)\wedge\frac1m$. By the first inequality in \eqref{eq:count}, we can cut out $\frac mk r_i$ disjoint sets of $A_i\setminus D_i$  with fibres of measure $\frac1m$. When $i$ ranges over $\{1,\ldots,n\}$, these sets are the slices $S_{n+1},\ldots,S_{n+n_{\bar A}}$. Then enlarge $D_i$ into $S_i$ using mass from the complement of $\left(\bigcup_{j=1}^n D_j\right)\cup \left(\bigcup_{j=n+1}^{n+n_{\bar A}}S_j\right)$. This is possible because the complement has fibres of measure
    \begin{equation*}
        1-\sum_{i=1}^n\alpha_i\wedge\frac1m-\sum_{i=1}^n\frac{r_i}k\geq \sum_{i=1}^n\Big(\frac1m-\alpha_i\wedge\frac1m\Big),
    \end{equation*}
    by the second inequality in \eqref{eq:count}. What remains is cut into $m -(n+n_{\bar A})$ slices, of fibre measure $\frac 1m$. They do not intersect any $B_i$ by construction of $D_i$.
\end{proof}

We now show how to choose the sets $B_i$ in \cref{lem:slicing} so that the slices $S_j$ for $j > n+n_{\bar A}$ have small total $\nu$ mass. This is done by choosing $B_i$ which concentrates all the singular $\nu$ mass over $A_i$.

\begin{lemma}\label{lem:thin}
    Let $\nu\in(\Linf)^\ast_+$, let $A\subset[0,1]^N$ be Borel and $\delta>0$. There is $\eta_0\in(0,1]$ such that for every $\eta\in(0,\eta_0]$ there is a Borel set $B\subset A$ with $\lambda(B^x)\le\eta$ for all $x\in[0,1]^{N-1}$ and
    \begin{equation*}
        \nu(S\setminus B)\le\delta\qquad\text{for every Borel } S\subset A \text{ with } \lambda(S^x)\le\eta_0 \text{ for all } x .
    \end{equation*}
    The same then holds for every smaller value of $\eta_0$.
\end{lemma}

\begin{proof}
    Let $\omega(r)=\sup\{\nu(S): S\subset A \text{ Borel},\ \lambda(S^x)\le r \text{ for all } x\}$. This function is nondecreasing and bounded by $\nu([0,1]^N)$; let $\omega_0=\lim_{r\downarrow0}\omega(r)$, and choose $\eta_0\in(0,1]$ with $\omega(2\eta_0)\le\omega_0+\delta/2$. Given $\eta\in(0,\eta_0]$, choose a Borel set $B\subset A$ with $\lambda(B^x)\le\eta$ for all $x$ and $\nu(B)\ge\omega(\eta)-\delta/2\ge\omega_0-\delta/2$. If $S$ is as in the statement, then $S\cup B\subset A$ has fibres of measure at most $\eta_0+\eta\le2\eta_0$. Therefore, by finite additivity,
    \begin{equation*}
        \nu(S\setminus B)=\nu(S\cup B)-\nu(B)\le\omega(2\eta_0)-\omega_0+\delta/2\le\delta.
    \end{equation*}
\end{proof}

\begin{proof}[Proof of \cref{prop:approx}]
    We argue by induction on $N$. For $N=0$ the theorem holds trivially.
    Let $N\ge1$, assume the theorem holds over $U_{N-1}$. Fix $\cA=(A_i)_{i=1}^n$ a Borel partition, $\nu\in\Linf(U_N)^\ast_+$ and $\eps>0$. By \cref{lem:thin}, applied to each of the sets $A_1,\dots,A_n$ with $\delta=\eps$, there is $\eta_0\in(0,1]$ for which the conclusion of \cref{lem:thin} holds for all of them. Let $k \in \mathbb{N}^\ast$ with $2/k\le\eta_0$, and let $\alpha_i$ and $\bar\cA$ be as before \cref{lem:slicing}, for this $k$. Let $\bar\nu$ be the pushforward of $\nu$ under $p$; it belongs to $\Linf(U_{N-1})^\ast_+$. By the induction hypothesis, there is an adapted grid $\bar\Pi$ of $[0,1]^{N-1}$ such that
    \begin{equation*}
        \Big\langle\bar\nu,\sum_{\bar A\in\bar\cA}1_{\bar A}\big(1-\E[1_{\bar A}\mid\bar\Pi]\big)\Big\rangle\leq\eps.
    \end{equation*}
    Let $m\ge nk$ be a multiple of $k$ such that, for all $i\in\{1,\dots,n\}$, all
    $\bar A\in\bar\cA$ with $\alpha_i>0$ on $\bar A$, and all $\bar P\in\bar\Pi$
    with $\lambda(\bar P)>0$:
    \begin{equation}\label{eq:m}
        \fint_{\bar P} m\alpha_i(x)\wedge 1\,dx\ \ge\ \fint_{\bar P}1_{\bar A}\,dx-\eps .
    \end{equation}
    This is possible since as $m\to\infty$, the functions $m\alpha_i\wedge1$ increase
    pointwise to $1_{\{\alpha_i>0\}}\ge1_{\bar A}$, so by monotone convergence the
    left-hand side converges to
    $\fint_{\bar P}1_{\{\alpha_i>0\}}\,dx\ge\fint_{\bar P}1_{\bar A}\,dx$.
    There are finitely many such triples $(i,\bar A,\bar P)$, and the left-hand side
    is nondecreasing in $m$.
    Since $1/m\le 1/k\le\eta_0$, \cref{lem:thin} gives Borel sets $B_i\subset A_i$ with $\lambda(B_i^x) \leq 1/m$ for all $x$ and such that $\nu(S\setminus B_i)\le\eps$ for every Borel $S\subset A_i$ with $\lambda(S^x)\le 2/k$ for all $x$.    By \cref{lem:slicing}, applied on each $\bar A\in\bar\cA$, there are $m$ Borel sets $S_j\subset[0,1]^N$, forming a partition of $[0,1]^N$, such that $\lambda(S_j^x)=1/m$ for all $x$ and such that (i)--(iii) of \cref{lem:slicing} hold above every $\bar A\in\bar\cA$.
    Here $S_j$ is the union over $\bar A\in\bar\cA$ of the $j$-th slices that \cref{lem:slicing} gives over $\bar A$.

    For each $i \in \{1,\ldots, n \}$, let
    \begin{equation*}
        E_i=\bigcup_{\bar A\in\bar\cA}\Big(\bigcup_{j=1,\,j\neq i}^n S_j\cup\bigcup_{j=n+n_{\bar A}+1}^m S_j\Big)\cap A_i\cap(\bar A\times[0,1]).
    \end{equation*}
    It is Borel, and $E_i\subset A_i\setminus B_i$ by (i).
    Above $x\in\bar A$, the fibre $E_i^x$ is in the complement of the fibre of $\bigcup_{j=n+1}^{n+n_{\bar A}}S_j$, which has measure $\frac{n_{\bar A}}{m}$ by \cref{lem:slicing}. Hence
    \begin{equation*}
        \lambda(E_i^x)\le1-\frac{n_{\bar A}}m=1-\sum_{l=1}^n\frac{(\lfloor k\alpha_l\rfloor - 1)^+}{k}\leq \frac{2n}k .
    \end{equation*}
    Hence $E_i$ is the union of $n$ Borel subsets of $A_i \setminus B_i$ with fibres of measure at most $2/k\leq \eta_0$. Each of them has $\nu$-mass at most $\eps$ by the choice of $B_i$, so $\nu(E_i)\le n\eps$.

    Define $\Pi$ as the adapted grid of $[0,1]^N$ with base $\bar\Pi$ and slices $S_j$, that is, the partition into the sets $(\bar P\times[0,1])\cap S_j$, $\bar P\in\bar\Pi$, $1\le j\le m$; it is an adapted grid by \cref{lem:slices}, since $\lambda(S_j^x)=1/m$ for all $x$.

    We claim that, for $\lambda$-a.e.\ $(x,y)\in[0,1]^N$, with $\bar A\in\bar\cA$ and $\bar P\in\bar\Pi$ the atoms containing $x$,
    \begin{equation}\label{eq:star}
        \sum_{i=1}^n1_{A_i}\big(1-\E[1_{A_i}\mid\Pi]\big)(x,y)\le1-\E[1_{\bar A}\mid\bar\Pi](x)+\eps+\sum_{i=1}^n1_{E_i}(x,y) .
    \end{equation}
    Let $i$ and $j$ be such that $(x,y)\in A_i\cap S_j$. Discarding a null set, we may assume that $\lambda(\bar P)>0$ and that $\alpha_i>0$ on $\bar A$. Then $\Gamma=(\bar P\times[0,1])\cap S_j$ is an atom of $\Pi$ with $\lambda(\Gamma)=\lambda(\bar P)/m>0$.
    Note that $\lambda(A_i\cap\Gamma)=\int_{\bar P}\lambda(S_j^u\cap A_i^u)\dd u$, thus
    \begin{equation*}
        \E[1_{A_i}\mid\Pi](x,y)=\fint_{\bar P}m\,\lambda(S_j^u\cap A_i^u)\dd u ,\qquad \E[1_{\bar A}\mid\bar\Pi](x)=\fint_{\bar P}1_{\bar A}\dd u .
    \end{equation*}
    The left-hand side of \eqref{eq:star} is $1-\E[1_{A_i}\mid\Pi](x,y)$, and three cases occur.
    \begin{itemize}
        \item If $(x,y)\in E_i$, the left-hand side is at most $1$.
        \item If $j=i$, \cref{lem:slicing} (i), which holds above every atom of $\bar\cA$, gives $m\,\lambda(S_i^u\cap A_i^u)=m\alpha_i(u)\wedge1$ for all $u$, so $\E[1_{A_i}\mid\Pi](x,y)\ge\fint_{\bar P}1_{\bar A}\dd u-\eps$ by \eqref{eq:m}.
        \item Otherwise $n<j\le n+n_{\bar A}$ by definition of $E_i$, and by \cref{lem:slicing} (ii) the set $S_j\cap(\bar A\times[0,1])$ lies in some $A_{i'}$, which is $A_i$ since it contains $(x,y)$.
        Hence $m\,\lambda(S_j^u\cap A_i^u)=1$ for $u\in\bar A$, and $\E[1_{A_i}\mid\Pi](x,y)\ge\fint_{\bar P}1_{\bar A}\dd u$.
    \end{itemize}

    Since $\bar\cA$ is a partition, \eqref{eq:star} reads
    \begin{equation*}
        \sum_{i=1}^n1_{A_i}\big(1-\E[1_{A_i}\mid\Pi]\big)\le\Big(\sum_{\bar A\in\bar\cA}1_{\bar A}\big(1-\E[1_{\bar A}\mid\bar\Pi]\big)\Big)\circ p+\eps+\sum_{i=1}^n1_{E_i}\qquad\lambda\text{-a.e.}
    \end{equation*}
    As $\nu$ is positive and does not charge null sets, we may integrate against $\nu$; by the choice of $\bar\Pi$ and since $\nu(E_i)\le n\eps$, we get
    \begin{equation*}
        \Big\langle\nu,\sum_{i=1}^n1_{A_i}\big(1-\E[1_{A_i}\mid\Pi]\big)\Big\rangle\le\big(1+\nu([0,1]^N)+n^2\big)\eps .
    \end{equation*}
    Since the factor does not depend on $\eps$ and $\eps>0$ is arbitrary, this proves the theorem.
\end{proof}

\section*{Declaration of AI use}
During the preparation of this work the authors used Claude to review the manuscript and improve the writing.

\bibliographystyle{amsplain}
\bibliography{refs}

@article{ADEH99,
  author  = {Artzner, P. and Delbaen, F. and Eber, J.-M. and Heath, D.},
  title   = {Coherent measures of risk},
  journal = {Mathematical Finance},
  volume  = {9},
  number  = {3},
  year    = {1999},
  pages   = {203--228},
  doi     = {10.1111/1467-9965.00068},
}

@article{BBBE20,
  author  = {Backhoff-Veraguas, J. and Bartl, D. and Beiglb{\"o}ck, M. and Eder, M.},
  title   = {All adapted topologies are equal},
  journal = {Probability Theory and Related Fields},
  volume  = {178},
  number  = {3--4},
  year    = {2020},
  pages   = {1125--1172},
  doi     = {10.1007/s00440-020-00993-8},
}

@article{BBP24,
  author  = {Bartl, D. and Beiglb{\"o}ck, M. and Pammer, G.},
  title   = {The {W}asserstein space of stochastic processes},
  journal = {Journal of the European Mathematical Society},
  volume  = {28},
  number  = {1},
  year    = {2026},
  pages   = {393--454},
  doi     = {10.4171/JEMS/1554},
}

@misc{BPS25,
  author       = {Beiglb{\"o}ck, M. and Pammer, G. and Schrott, S.},
  title        = {A {B}renier theorem on {$(\mathcal P_2(\dots\mathcal P_2(H)\dots),W_2)$} and applications to adapted transport},
  howpublished = {Preprint, \href{https://arxiv.org/abs/2509.03506}{arXiv:2509.03506}},
  year         = {2025},
}

@misc{BPS26,
  author       = {Beiglb{\"o}ck, M. and Pesenti, S. M. and Sylvestre, M.},
  title        = {Adapted law invariance and time-consistent dynamic risk measures},
  howpublished = {Preprint, \href{https://arxiv.org/abs/2607.04392}{arXiv:2607.04392v2}},
  year         = {2026},
}

@article{BPfS24,
  author  = {Beiglb{\"o}ck, M. and Pfl{\"u}gl, S. and Schrott, S.},
  title   = {A probabilistic view on the adapted {W}asserstein distance},
  journal = {Stochastic Processes and their Applications},
  volume  = {201},
  year    = {2026},
  pages   = {105032},
  doi     = {10.1016/j.spa.2026.105032},
}

@article{FS02,
  author  = {F{\"o}llmer, H. and Schied, A.},
  title   = {Convex measures of risk and trading constraints},
  journal = {Finance and Stochastics},
  volume  = {6},
  number  = {4},
  year    = {2002},
  pages   = {429--447},
  doi     = {10.1007/s007800200072},
}

@article{FG05,
  author  = {Frittelli, M. and {Rosazza Gianin}, E.},
  title   = {Law invariant convex risk measures},
  journal = {Advances in Mathematical Economics},
  volume  = {7},
  year    = {2005},
  pages   = {33--46},
  doi     = {10.1007/4-431-27233-X_2},
}

@article{HK84,
  author  = {Hoover, D. N. and Keisler, H. J.},
  title   = {Adapted probability distributions},
  journal = {Transactions of the American Mathematical Society},
  volume  = {286},
  number  = {1},
  year    = {1984},
  pages   = {159--201},
  doi     = {10.1090/S0002-9947-1984-0756035-8},
}

@article{JST06,
  author  = {Jouini, E. and Schachermayer, W. and Touzi, N.},
  title   = {Law invariant risk measures have the {F}atou property},
  journal = {Advances in Mathematical Economics},
  volume  = {9},
  year    = {2006},
  pages   = {49--71},
  doi     = {10.1007/4-431-34342-3_4},
}

@article{KS09,
  author  = {Kupper, M. and Schachermayer, W.},
  title   = {Representation results for law invariant time consistent functions},
  journal = {Mathematics and Financial Economics},
  volume  = {2},
  number  = {3},
  year    = {2009},
  pages   = {189--210},
  doi     = {10.1007/s11579-009-0019-9},
}

@article{Kus01,
  author  = {Kusuoka, S.},
  title   = {On law invariant coherent risk measures},
  journal = {Advances in Mathematical Economics},
  volume  = {3},
  year    = {2001},
  pages   = {83--95},
  doi     = {10.1007/978-4-431-67891-5_4},
}

@article{Pfl09,
  author  = {Pflug, G. {\relax Ch}.},
  title   = {Version-independence and nested distributions in multistage stochastic optimization},
  journal = {SIAM Journal on Optimization},
  volume  = {20},
  number  = {3},
  year    = {2010},
  pages   = {1406--1420},
  doi     = {10.1137/080718401},
}

\end{document}